\documentclass[11pt, reqno]{amsart}

\usepackage[utf8]{inputenc}
\usepackage[T1]{fontenc}
\usepackage{amsmath, amssymb, amsthm}
\usepackage{xcolor}
\usepackage{hyperref}

\theoremstyle{plain}
\newtheorem{theorem}{Theorem}[section]
\newtheorem{proposition}[theorem]{Proposition}

\theoremstyle{definition}

\newtheorem{remark}[theorem]{Remark}

\newcommand{\C}{\mathbb{C}}
\newcommand{\Z}{\mathbb{Z}}
\newcommand{\R}{\mathbb{R}}
\newcommand{\CP}{\mathbb{CP}}
\newcommand{\F}{\mathbb{F}}
\newcommand{\OO}{\mathcal{O}}
\newcommand{\PP}{\mathbb{P}}

\definecolor{chggreen}{RGB}{0,140,0}

\title[Bi-Lipschitz equivalent complex cones with non-homeomorphic bases]{Bi-Lipschitz equivalent complex cones with non-homeomorphic bases}

\author[A. Fernandes]{Alexandre Fernandes}
\address{Departamento de Matem\'atica, Universidade Federal do Cear\'a, Rua Campus do Pici, s/n, Bloco 914, Pici, 60440-900, Fortaleza-CE, Brazil}
\email{alex@mat.ufc.br}

\author[Z. Jelonek]{Zbigniew Jelonek}
\address{Instytut Matematyczny, Polska Akademia Nauk, \'Sniadeckich 8, 00-656 Warszawa, Poland}
\email{najelone@cyf-kr.edu.pl}

\author[J. E. Sampaio]{Jos\'e Edson Sampaio}
\address{Departamento de Matem\'atica, Universidade Federal do Cear\'a, Rua Campus do Pici, s/n, Bloco 914, Pici, 60440-900, Fortaleza-CE, Brazil}
\email{edsonsampaio@mat.ufc.br}

\subjclass[2020]{14B05, 32S50, 58K30 (Primary) 58K20 (Secondary)}
\thanks{The first named author was partially supported by CNPq-Brazil grant 304700/2021-5.
The second named author is partially supported by the grant of Narodowe Centrum Nauki, number 2024/55/B/ST1/01412.
The third named author was partially supported by CNPq-Brazil grants 303375/2025-6, 404611/2025-7 and by the Serrapilheira Institute (grant number Serra -- R-2110-39576).
}

\date{November 25, 2026}

\begin{document}

\begin{abstract}
We construct an explicit pair of complex affine cones $\Lambda_1$ and $\Lambda_2$ of dimension $3$ {that are bi-Lipschitz equivalent but have} non-homeomorphic
bases. In particular, General Metric Question B from \cite{FJS23} has a negative answer. \end{abstract}

\maketitle

\section{Introduction}
In \cite{FJS23} the following question was stated:

\vspace{2mm}
\noindent {\bf General Metric Question B} {(Question~B$_{\mathrm{Abs\text{-}Lip}}$ in \cite{FJS23})}{\bf .} {\it Let $X\subset \mathbb{C}^n$ and $Y\subset \mathbb{C}^m$ be two complex analytic sets with $\dim X=\dim Y=d$. If $(X,0)$ and $(Y,0)$ are bi-Lipschitz homeomorphic, is there a homeomorphism $h\colon E_{0}(X)\to E_{0}(Y)$? }
\vspace{2mm}

{Here $E_{0}(X)$ denotes the (projective) base of the tangent cone $C_0(X)$ of $X$ at $0$, that is, the projectivization of $C_0(X)$.} In this note we modify the approach from \cite{bfsv} to obtain a negative answer to this question.

Recall that an oriented $S^1$-bundle over a manifold $M$ is determined up to isomorphism by its Euler class $e \in H^2(M; \Z)$; for the unit circle bundle of a Hermitian holomorphic line bundle $L \to M$, the Euler class is $c_1(L)$. If $M \subset \CP^N$ is a smooth projective variety, the link at the origin of the affine cone over $M$ is the unit circle bundle of $\OO_M(-1)$. It is classical that the total space of such a circle bundle does not determine the base; circle bundles over del Pezzo surfaces, for instance, are a standard source of examples in Sasakian geometry (see \cite{BG01, BGN03}). We use this phenomenon for two very ample line bundles on non-homeomorphic surfaces, namely $\OO(1,1)$ on $\CP^1 \times \CP^1$ and the anticanonical bundle of the first Hirzebruch surface $\F_1$: both circle bundles are diffeomorphic to $S^2 \times S^3$.

As a consequence, there exist two $3$-dimensional bi-Lipschitz equivalent complex cones $\Lambda_1 \subset \C^4$ and $\Lambda_2 \subset \C^6$ with non-homeomorphic smooth bases, so General Metric Question B has a negative answer. The real version of this question was already answered negatively in \cite{FJS23}, by means of cones in $\R^8$; here we treat the complex case. In the example of \cite{bfsv} the two cones are built over the same surface $\CP^1 \times \CP^1$, embedded in two different ways; the new ingredient here is a change of the base surface.

\section{Construction of the Base Surfaces and Very Ample Bundles}

\subsection{The First Surface: \texorpdfstring{$M_1 = \CP^1 \times \CP^1$}{M1 = CP1 x CP1}}
Let $M_1 = \CP^1 \times \CP^1$. Topologically, $M_1 \cong S^2 \times S^2$. Its second integral cohomology is generated by the pullbacks {$h_1, h_2$} of the hyperplane classes from each factor:
\[
H^2(M_1; \Z) = {\Z h_1 \oplus \Z h_2},
\]
with {$h_1^2 = h_2^2 = 0$ and $h_1 \cdot h_2 = 1$}.

Consider the exterior tensor product line bundle
\[
L_1 = \OO_{\CP^1}(1) \boxtimes \OO_{\CP^1}(1) = \OO(1,1).
\]
The complete linear system $|L_1|$ induces the Segre embedding $\Phi_{|L_1|} \colon \CP^1 \times \CP^1 \to \CP^3$, realizing $M_1$ as a smooth quadric surface of degree {$\deg M_1 = (h_1 + h_2)^2 = 2$} in $\CP^3$. {In coordinates, $\Phi_{|L_1|}([s_0:s_1],[t_0:t_1]) = [s_0t_0 : s_0t_1 : s_1t_0 : s_1t_1]$, and we let $\Lambda_1 \subset \C^4$ be the affine cone over $\Phi_{|L_1|}(M_1)$, that is,
\[
\Lambda_1 = \{z_0 z_3 - z_1 z_2 = 0\} = \{(s_0t_0, s_0t_1, s_1t_0, s_1t_1) : s, t \in \C^2\}.
\]
}

\subsection{The Second Surface: \texorpdfstring{$M_2 = \F_1$}{M2 = F1}}
Let $M_2 = \F_1 = \PP(\OO_{\CP^1} \oplus \OO_{\CP^1}(1))$ be the first Hirzebruch surface. Geometrically, $M_2$ is isomorphic to the blow-up of $\CP^2$ at a single point $p${. Explicitly, taking $p = [0:0:1]$,}
{
\[
M_2 = \mathrm{Bl}_p\CP^2 = \{([x:y:z],[u:v]) \in \CP^2 \times \CP^1 : xv - yu = 0\}.
\]
The first projection $\sigma\colon M_2 \to \CP^2$ is an isomorphism over $\CP^2 \setminus \{p\}$, since there $[u:v] = [x:y]$, and its fibre over $p$ is the exceptional curve $E = \{p\} \times \CP^1$. The second projection $\rho\colon M_2 \to \CP^1$ is a $\CP^1$-bundle whose fibre over $[u:v]$ is the strict transform of the line through $p$ with direction $[u:v]$, and $E$ is a section of $\rho$ with self-intersection $-1$; this is the description of $M_2$ as the Hirzebruch surface $\F_1$.
Topologically, $M_2 \cong \CP^2 \# \overline{\CP^2}$, where $\overline{\CP^2}$ denotes $\CP^2$ with the opposite orientation. This is an instance of the general fact that the blow-up of a complex surface $X$ at a point is diffeomorphic, preserving orientations, to $X \# \overline{\CP^2}$. Indeed, a tubular neighbourhood of the exceptional curve is the disc bundle of its normal bundle $\OO_E(-1)$, which has Euler number $-1$; since a line in $\CP^2$ has self-intersection $+1$, this disc bundle is diffeomorphic to $\overline{\CP^2}$ minus an open ball, and the blow-up replaces a small ball around $p$ by it.
}
Its second cohomology is given by
\[
H^2(M_2; \Z) = \Z H \oplus \Z E,
\]
with $H^2 = 1$, $E^2 = -1$, and $H \cdot E = 0$, where $H$ is the pullback of the hyperplane class on $\CP^2$ and $E$ is the class of the exceptional divisor.

Consider the line bundle $L_2 = \OO_{M_2}(3H - E)${; since $c_1(TM_2) = 3H - E$, it is the anticanonical bundle $\omega_{M_2}^{-1}$ of $M_2$}. {By \cite[Corollary~V.2.18]{Har77}, on the rational ruled surface $X_e$ ($e \geq 0$) a divisor $D \equiv aC_0 + bf$ is very ample if and only if it is ample, if and only if $a > 0$ and $b > ae$. For $\F_1 = X_1$ we have $C_0 = E$ and $f = H - E$, so $aC_0 + bf = bH - (b-a)E$; hence a class $\alpha H - \beta E$ is very ample if and only if $\alpha > \beta \geq 1$.} Since $3 > 1 \geq 1$, $L_2$ is very ample. {Its sections correspond to plane cubics passing through $p$, so}
\[
h^0(M_2, \OO_{M_2}(3H - E)) = \binom{3+2}{2} - 1 = 9,
\]
{and the very ample} complete linear system $|3H - E|$ embeds $M_2$ into $\CP^8$ as a smooth rational surface of degree $\deg M_2 = (3H - E)^2 = 9 - 1 = 8$ {(the anticanonical del Pezzo surface of degree $8$).}

{
Explicitly, since the sections of $\OO_{M_2}(3H - E)$ are the cubic forms in $x, y, z$ without the monomial $z^3$, this embedding is induced by the rational map
\begin{gather*}
\varphi\colon \CP^2 \dashrightarrow \CP^8,\\
[x:y:z] \mapsto [x^3 : x^2y : xy^2 : y^3 : x^2z : xyz : y^2z : xz^2 : yz^2],
\end{gather*}
which is defined outside $p$ and extends to an embedding of $M_2 = \mathrm{Bl}_p\CP^2$; we write $[w_0 : \dots : w_8]$ for the homogeneous coordinates on $\CP^8$. (The nine exponents $(a,b)$ of $x^a y^b$ are the lattice points of the trapezoid with vertices $(1,0)$, $(0,1)$, $(3,0)$, $(0,3)$, the moment polygon of the toric surface $\F_1$ with this polarization.) In the chart $\{u = 1,\ z = 1\}$ of $M_2$, with coordinates $(x, v)$, $y = vx$ and $E = \{x = 0\}$, all coordinates of $\varphi$ are divisible by $x$, and dividing by $x$ gives
\[
[x^2 : vx^2 : v^2x^2 : v^3x^2 : x : vx : v^2x : 1 : v].
\]
Hence $\varphi$ maps $E$ isomorphically onto the line $\{w_0 = \dots = w_6 = 0\}$ of $\CP^8$, in accordance with $(3H - E) \cdot E = 1$. Similarly, the fibres of $\rho$ are mapped onto conics, since $(3H - E) \cdot (H - E) = 2$, and the strict transforms of the lines not passing through $p$ onto twisted cubics, since $(3H - E) \cdot H = 3$.}

{
Let $\psi\colon \C^3 \to \C^9$ be given by the same nine monomials. Since $\psi(tw) = t^3\psi(w)$, the image $\psi(\C^3)$ is a union of complex lines through $0$, and the affine cone over $\varphi(M_2)$ is
\[
\widehat{\Lambda}_2 = \overline{\psi(\C^3)} = \psi(\C^3) \cup \{(0, \dots, 0, a, b) : a, b \in \C\} \subset \C^9;
\]
the plane in this union, which is the cone over $\varphi(E)$, lies only in the closure, because $\psi$ maps the $z$-axis to $0$.
}

{
The secant variety of $M_2 \subset \CP^8$ has dimension at most $5$, so a generic linear subspace $W \cong \CP^2$ of $\CP^8$ does not meet it, and the linear projection from $W$ maps $M_2$ isomorphically onto a smooth surface $M_2' \subset \CP^5$ whose hyperplane bundle pulls back to $L_2$ (compare with \cite{bfj}). We identify $M_2'$ with $M_2$ and let $\Lambda_2 \subset \C^6$ be the affine cone over $M_2'$; its degree is $(3H - E)^2 = 8$. In coordinates, if $\ell\colon \C^9 \to \C^6$ is the linear map whose kernel is the cone over $W$, then $\Lambda_2 = \ell(\widehat{\Lambda}_2)$ is the closure of $(\ell \circ \psi)(\C^3)$, that is, of the image of the map $\C^3 \to \C^6$ whose six coordinates are generic linear combinations of the nine cubic monomials above. For this polarization one cannot go further: a smooth surface in $\CP^4$ of degree $d$, with hyperplane class $\eta$ and canonical class $\kappa$, satisfies the double point formula $d^2 - 10d - 5\,\eta \cdot \kappa - 2\kappa^2 + 12\chi(\OO) = 0$ \cite[Appendix~A, \S4]{Har77}, whereas for $(\F_1, 3H - E)$ the left-hand side equals $64 - 80 + 40 - 16 + 12 = 20 \neq 0$.
}

\subsection{\texorpdfstring{{The links of the cones}}{The links of the cones}}\label{subsec:links}

For $i \in \{1, 2\}$, put $n_1 = 4$ and $n_2 = 6$. Thus $\Lambda_i \subset \C^{n_i}$ is the affine cone over a smooth surface in $\CP^{n_i - 1}$ that is isomorphic to $M_i$ and whose hyperplane bundle pulls back to $L_i$. Let
\[
K_i := \Lambda_i \cap S^{2n_i - 1}
\]
be the link of $\Lambda_i$ at the origin. Since $\Lambda_i \setminus \{0\}$ is the total space of the tautological bundle $\OO_{M_i}(-1) = L_i^{-1}$ minus its zero section, $K_i$ is the unit circle bundle $S(L_i^{-1})$ with respect to the restriction of the Fubini--Study metric; in particular, $K_i$ is a closed smooth $5$-manifold. We denote by $\pi_i \colon K_i \to M_i$ the projection and orient the fibres by the complex structure of $L_i^{-1}$, so that $\pi_i$ is an oriented $S^1$-bundle with Euler class
\begin{align*}
e_1 &= c_1(L_1^{-1}) = -c_1(L_1) = -h_1 - h_2,\\
e_2 &= c_1(L_2^{-1}) = -c_1(L_2) = -3H + E.
\end{align*}
Finally, since $\Lambda_i$ is a cone, it coincides with its tangent cone at $0$, so $E_0(\Lambda_i) = M_i$.

\section{Topological Distinction of the Base Manifolds}

\begin{proposition}\label{prop:nonhomeo}
The complex surfaces $M_1$ and $M_2$ are not homeomorphic {(in fact, they are not even homotopy equivalent)}.
\end{proposition}

\begin{proof}
For any closed, oriented topological $4$-manifold $M$, the intersection form $Q_M \colon H^2(M; \Z) \times H^2(M; \Z) \to \Z$ given by $Q_M(\alpha, \beta) = \langle \alpha \smile \beta, [M] \rangle$ is{, up to sign, a homotopy} invariant.
\begin{itemize}
    \item {On $M_1$, every class $x = a h_1 + b h_2 \in H^2(M_1; \Z)$ satisfies} $Q_{M_1}(x, x) = 2ab \equiv 0 \pmod{2}$, so $Q_{M_1}$ is an even form.
    \item On $M_2$, the exceptional class $E$ satisfies $Q_{M_2}(E, E) = -1 \equiv 1 \pmod{2}$, so $Q_{M_2}$ is an odd form.
\end{itemize}
Since the parity of the intersection form is invariant under {homotopy equivalences, $M_1$ and $M_2$ are not homotopy equivalent; in particular, they are not homeomorphic}.
\end{proof}

\begin{remark}
{Both $M_1$ and $M_2$ are $\CP^1$-bundles over $\CP^1$, namely the Hirzebruch surfaces $\F_0$ and $\F_1$. Since $\pi_1(SO(3)) \cong \Z/2\Z$, there are exactly two oriented $S^2$-bundles over $S^2$ up to isomorphism, and $M_1 \cong S^2 \times S^2$ and $M_2 \cong \CP^2 \# \overline{\CP^2}$ are their total spaces. These two manifolds have the same Euler characteristic ($4$), second Betti number ($2$) and signature ($0$); they are distinguished exactly by the parity of the intersection form or, equivalently, by $w_2$: $M_1$ is spin and $M_2$ is not.}
\end{remark}

\section{Diffeomorphism of the Total Spaces}

To prove that {$K_1$ and $K_2$} are diffeomorphic, we compute their topological invariants and apply the classification of simply connected $5$-manifolds due to Smale \cite{Sma62} and Barden \cite{Bar65}.

\begin{theorem}[{Smale}] \label{thm:barden-smale}
{Let $M$ be a closed, smooth, simply connected, spin ($w_2 = 0$) $5$-manifold such that $H_2(M; \Z) \cong \Z^r$ is torsion-free. Then $M$ is diffeomorphic to $S^5$ if $r = 0$, and to the connected sum of $r$ copies of $S^2 \times S^3$ if $r \geq 1$. In particular, if $H_2(M; \Z) \cong \Z$, then $M$ is diffeomorphic to $S^2 \times S^3$.}
\end{theorem}

{Barden \cite{Bar65} extended this classification to the non-spin case, where $w_2$, regarded as a homomorphism $H_2(M; \Z) \to \Z/2\Z$, enters as an additional invariant; for instance, a closed, smooth, simply connected $5$-manifold with $H_2 \cong \Z$ and $w_2 \neq 0$ is diffeomorphic to the non-trivial $S^3$-bundle over $S^2$.}

\begin{proposition}\label{prop:links}
Both {$K_1$ and $K_2$} are diffeomorphic to $S^2 \times S^3$.
\end{proposition}

\begin{proof}
Let {$\pi_i \colon K_i \to M_i$} denote the projection of the $S^1$-bundle with Euler class $e_i$ for $i \in \{1, 2\}$ {(see Subsection~\ref{subsec:links})}.

\medskip
\noindent \textbf{Step 1: Simple connectivity ({$\pi_1(K_i) = 0$}).} Since both $M_1$ and $M_2$ are simply connected, the long exact sequence in homotopy for the fibration {$S^1 \to K_i \xrightarrow{\pi_i} M_i$} yields
\[
\pi_2(M_i) \xrightarrow{\;\partial\;} \pi_1(S^1) \to {\pi_1(K_i)} \to 0.
\]
Under the Hurewicz isomorphism $\pi_2(M_i) \cong H_2(M_i; \Z)$, the connecting homomorphism $\partial \colon H_2(M_i; \Z) \to \Z$ is given by evaluation against the Euler class: $\partial(\alpha) = \langle e_i, \alpha \rangle$.
\begin{itemize}
    \item For $i = 1$, {$e_1 = -h_1 - h_2$} is primitive ($\gcd(-1, -1) = 1$), so $\partial$ is surjective.
    \item For $i = 2$, {$e_2 = -3H + E$} is primitive ($\gcd(-3, 1) = 1$), so $\partial$ is surjective.
\end{itemize}
In both cases, {$\pi_1(K_i) = 0$}.

\medskip
\noindent \textbf{Step 2: Second homology ({$H_2(K_i; \Z) \cong \Z$}).} Consider the Gysin exact sequence for the oriented $S^1$-bundle {$\pi_i \colon K_i \to M_i$}:
\[
H^0(M_i; \Z) \xrightarrow{\smile e_i} H^2(M_i; \Z) \xrightarrow{\pi_i^*} {H^2(K_i; \Z)} \to H^1(M_i; \Z) = 0.
\]
Thus, {$H^2(K_i; \Z)$} $\cong H^2(M_i; \Z) / \Z e_i$. Since $e_1$ and $e_2$ are primitive elements in $H^2(M_i; \Z) \cong \Z^2$, the quotient {$H^2(K_i; \Z)$} is torsion-free of rank $1$, so {$H^2(K_i; \Z) \cong \Z$}. {By the Universal Coefficient Theorem and $H_1(K_i; \Z) = 0$, we have $H^2(K_i; \Z) \cong \operatorname{Hom}(H_2(K_i; \Z), \Z)$}, so {$H_2(K_i; \Z)$} has rank one; this,
however, does not detect torsion in {$H_2(K_i; \Z)$}. To see that there is none, we
use the Gysin sequence in degree $3$: since {$H^3(M_i; \Z) = 0$}, it gives an exact
sequence:
\[
0 \to {H^3(K_i; \Z)} \xrightarrow{(\pi_i)_*} H^2(M_i; \Z) {\xrightarrow{\;\smile e_i\;}} H^4(M_i; \Z) \cong \Z.
\]
Thus {$H^3(K_i; \Z)$} $\cong \ker(x \mapsto x \cdot e_i)$, a subgroup of $\Z^2$ of rank one (the intersection form is nondegenerate), namely {$\Z(h_1 - h_2)$} for $i = 1$ and $\Z(3E-H)$ for $i = 2$. By Poincar\'e duality, {$H_2(K_i; \Z) \cong H^3(K_i; \Z) \cong \Z$}.

\medskip
\noindent \textbf{Step 3: Spin condition ({$w_2(TK_i) = 0$}).} Because the vertical tangent bundle of an oriented $S^1$-bundle is trivial, {$TK_i$} $\cong \pi_i^* TM_i \oplus \underline{\R}$, which implies {$w_2(TK_i)$} $= \pi_i^* w_2(TM_i)$. From the mod-$2$ Gysin sequence, the kernel of $\pi_i^* \colon H^2(M_i; \Z/2\Z) \to {H^2(K_i; \Z/2\Z)}$ is generated by $e_i \pmod{2}$, so $\ker(\pi_i^*) = \{0, e_i \pmod{2}\}$. Therefore, {$w_2(TK_i) = 0$} if and only if $w_2(TM_i) \equiv 0 \pmod{2}$ or $w_2(TM_i) \equiv e_i \pmod{2}$.
\begin{itemize}
    \item On $M_1$, {$c_1(TM_1) = 2h_1 + 2h_2$}, so $w_2(TM_1) \equiv 0 \pmod{2}$. Hence $w_2(TM_1) \in \ker(\pi_1^*)$, which gives {$w_2(TK_1)$} $= \pi_1^*(0) = 0$.
    \item On $M_2$, {$c_1(TM_2) = 3H - E = -e_2$ (recall that $L_2$ is anticanonical)}, so $w_2(TM_2) \equiv H + E \pmod{2}$. Meanwhile, $e_2 = -3H + E \equiv H + E \pmod{2}$. Thus $w_2(TM_2) \equiv e_2 \pmod{2}$, meaning $w_2(TM_2) \in \ker(\pi_2^*)$ and therefore {$w_2(TK_2) = 0$}.
\end{itemize}
By Theorem~\ref{thm:barden-smale}, both {$K_1$ and $K_2$} are diffeomorphic to $S^2 \times S^3$.
\end{proof}

\begin{remark}
{The choice of $L_2$ is the simplest possible among complete linear systems on $\F_1$. Indeed, by Steps~1 and~3, the link associated with a very ample class $\alpha H - \beta E$ ($\alpha > \beta \geq 1$), whose Euler class is $-\alpha H + \beta E$, is simply connected if and only if $\gcd(\alpha, \beta) = 1$, and it is then spin if and only if $\alpha \equiv \beta \equiv 1 \pmod 2$, because $w_2(TM_2) \equiv H + E$ and $-\alpha H + \beta E \equiv \alpha H + \beta E \pmod 2$. The smallest such class is $3H - E$. For example, $|2H - E|$ embeds $\F_1$ in $\CP^4$ as the cubic scroll, but the corresponding link is not spin; hence, by \cite{Bar65}, it is the non-trivial $S^3$-bundle over $S^2$ rather than $S^2 \times S^3$.}
\end{remark}

\begin{remark}
{$K_1$} is the link of the ordinary quadratic cone {$\Lambda_1 = \{z_0 z_3 - z_1 z_2 = 0\}$} $\subset \C^4$, while {$K_2$} is the link of the affine cone {$\Lambda_2 \subset \C^6$} over the degree-$8$ embedding of $\F_1$ induced by $|3H - E|$ {followed by a generic projection to $\CP^5$}. {Although the projective bases $M_1$ and $M_2$ of these cones are not homeomorphic}, their links at the origin are diffeomorphic as smooth $5$-manifolds{; in particular, the cones $\Lambda_1$ and $\Lambda_2$ themselves are homeomorphic. Note also that $\Lambda_1$ and $\Lambda_2$ have multiplicities $2$ and $8$ at the origin, respectively; together with Theorem~\ref{thm:main} below, this gives another example showing that the multiplicity is not a bi-Lipschitz invariant (cf.\ \cite{bfsv})}.
\end{remark}

Using Proposition~2.3 from \cite{FJS23}, we obtain:

\begin{theorem}\label{thm:main}
There exist two $3$-dimensional complex cones $\Lambda_1 \subset \C^4$ and $\Lambda_2 \subset \C^6$ with {non-homeomorphic} smooth bases {which are equivalent via a semi-algebraic bi-Lipschitz homeomorphism}. In particular, General Metric Question B from \cite{FJS23} has a negative answer.
\end{theorem}

\begin{proof}
{
By Proposition~\ref{prop:links}, the links $K_1$ and $K_2$ of $\Lambda_1$ and $\Lambda_2$ are diffeomorphic. By \cite[Corollary 11]{kol}, $K_1$ and $K_2$ are Nash diffeomorphic. A diffeomorphism between compact smooth submanifolds of Euclidean spaces is bi-Lipschitz with respect to the Euclidean (outer) distances; hence $K_1$ and $K_2$ are semi-algebraically bi-Lipschitz equivalent. Via a linear isometric inclusion $\C^4 \subset \C^6$, both cones lie in the same Euclidean space $\C^6 = \R^{12}$, so Proposition~2.3 of \cite{FJS23} shows that $\Lambda_1$ and $\Lambda_2$ are semi-algebraically bi-Lipschitz equivalent.
}
{Finally, $E_0(\Lambda_i) = M_i$ for $i = 1, 2$ (see Subsection~\ref{subsec:links}), and $M_1$ and $M_2$ are not homeomorphic by Proposition~\ref{prop:nonhomeo}.}
\end{proof}

\bigskip

\noindent{\bf AI disclosure:} During the preparation of this manuscript, the authors used AI assistants Gemini and Claude to refine and revise the manuscript. The authors take full responsibility for the content and accuracy of the final manuscript.

\end{document}